\documentclass[a4paper,12pt]{extarticle}
\usepackage{geometry}
\usepackage[T1]{fontenc}
\usepackage{lmodern}
\usepackage[utf8]{inputenc}
\usepackage[english]{babel}
\usepackage{amsmath}
\usepackage{amsthm}
\usepackage{amssymb}
\usepackage{fancyhdr}
\usepackage{setspace}
\usepackage{graphicx}
\usepackage{colortbl}
\usepackage{tikz}
\usetikzlibrary{arrows.meta}
\usepackage{float}
\usepackage{pgf}
\usepackage{subcaption}
\usepackage{listings}
\usepackage{indentfirst}
\usepackage{xurl}
\usepackage[colorlinks,citecolor=blue,linkcolor=blue,bookmarks=false,hypertexnames=true,urlcolor=blue]{hyperref}
\hypersetup{pdftitle={Markov Polynomials and Cohn Matrices},pdfauthor={Mikhail Dalinger},pdflang={en}}
\usepackage{mathtools}
\usepackage{booktabs}
\usepackage[flushleft]{threeparttable}
\usepackage{tablefootnote}
\usepackage{titlesec}

\titleformat{\section}{\normalfont\large\bfseries}{\thesection}{1em}{}
\titleformat{\subsection}{\normalfont\large\bfseries}{\thesubsection}{1em}{}

\graphicspath{{graphics/}}

\makeatletter
\renewcommand{\@biblabel}[1]{[#1]}
\makeatother

\newtheorem{Le}{Lemma}

\newtheorem{Pred}{Proposition}

\renewcommand{\phi}{\varphi}

\newtheorem{theorem}{Theorem}
\newtheorem*{theorem*}{Theorem}

\newtheoremstyle{noname}{}{}{\itshape}{}{\bfseries}{}{.5em}{}
\theoremstyle{noname}

\theoremstyle{plain}

\newcommand{\Z}{\mathbb Z}
\newcommand{\N}{\mathbb N}

\begin{document}
\setcounter{page}{1}

\title{\bfseries Markov Polynomials and Cohn Matrices}

\author{Mikhail Dalinger\\
\normalsize National Research University Higher School of Economics\\
\normalsize \texttt{mikhail.dalinger@gmail.com}}

\date{\today}

\maketitle

\begin{center}
    \textbf{\large Abstract}
\end{center}
We study Markov polynomials, which generalize Markov numbers.
Our main result is a proof of a conjecture posed by Evans, Veselov, and Winn in 2025.
The principal tool in the proof is the family of generalized Cohn matrices introduced in the same paper.

\section{Introduction}

\subsection{Markov polynomials}

\begin{figure}[H]
    \centering
    \begin{tikzpicture}[
        scale=0.8,
    transform shape,
        line width=0.48pt,
        triple/.style={
            font=\small,
            inner sep=2pt,
            minimum width=1.5cm
        },
        middle/.style={
            triple,
            minimum width=2.2cm
        },
        leaf/.style={
            font=\small,
            anchor=west,
            inner sep=3pt
        },
        markov/.style={
            font=\large,
            text=blue!75!black,
            inner sep=0pt
        }
    ]

        \node[triple] (A) at (0,0) {$(1,1,1)$};
        \node[triple] (B) at (1.85,0) {$(1,1,2)$};
        \node[triple] (C) at (3.70,0) {$(1,2,5)$};

        \node[middle] (D1) at (6.6,2.8)
            {$(1,5,13)$};
        \node[middle] (D2) at (6.6,-2.8)
            {$(2,5,29)$};

        \node[middle] (E1) at (10.1,4.2)
            {$(1,13,34)$};
        \node[middle] (E2) at (10.1,1.4)
            {$(5,13,194)$};
        \node[middle] (E3) at (10.1,-1.4)
            {$(5,29,433)$};
        \node[middle] (E4) at (10.1,-4.2)
            {$(2,29,169)$};

        \draw (A.east) -- (B.west);
        \draw (B.east) -- (C.west);

        \draw (C.east) -- (D1.west);
        \draw (C.east) -- (D2.west);

        \draw (D1.east) -- (E1.west);
        \draw (D1.east) -- (E2.west);
        \draw (D2.east) -- (E3.west);
        \draw (D2.east) -- (E4.west);

        \foreach \parentNode/\upperTriple/\lowerTriple/\regionValue in {
            E1/{(1,34,89)}/{(13,34,1325)}/34,
            E2/{(13,194,7561)}/{(5,194,2897)}/194,
            E3/{(5,433,6466)}/{(29,433,37666)}/433,
            E4/{(29,169,14701)}/{(2,169,985)}/169
        }{
            \draw (\parentNode.east) -- ++(1.65,0.7)
                node[leaf] {$\upperTriple$};

            \draw (\parentNode.east) -- ++(1.65,-0.7)
                node[leaf] {$\lowerTriple$};

            \path (\parentNode.east) ++(1.85,0)
                node[markov] {$\regionValue$};
        }

        \node[markov] at (3.7,2.8) {$1$};
        \node[markov] at (3.7,-2.8) {$2$};
        \node[markov] at (6.6,0) {$5$};
        \node[markov] at (10.1,2.8) {$13$};
        \node[markov] at (10.1,-2.8) {$29$};

    \end{tikzpicture}
    \caption{The tree of Markov triples.}
    \label{fig:markofftree}
\end{figure}
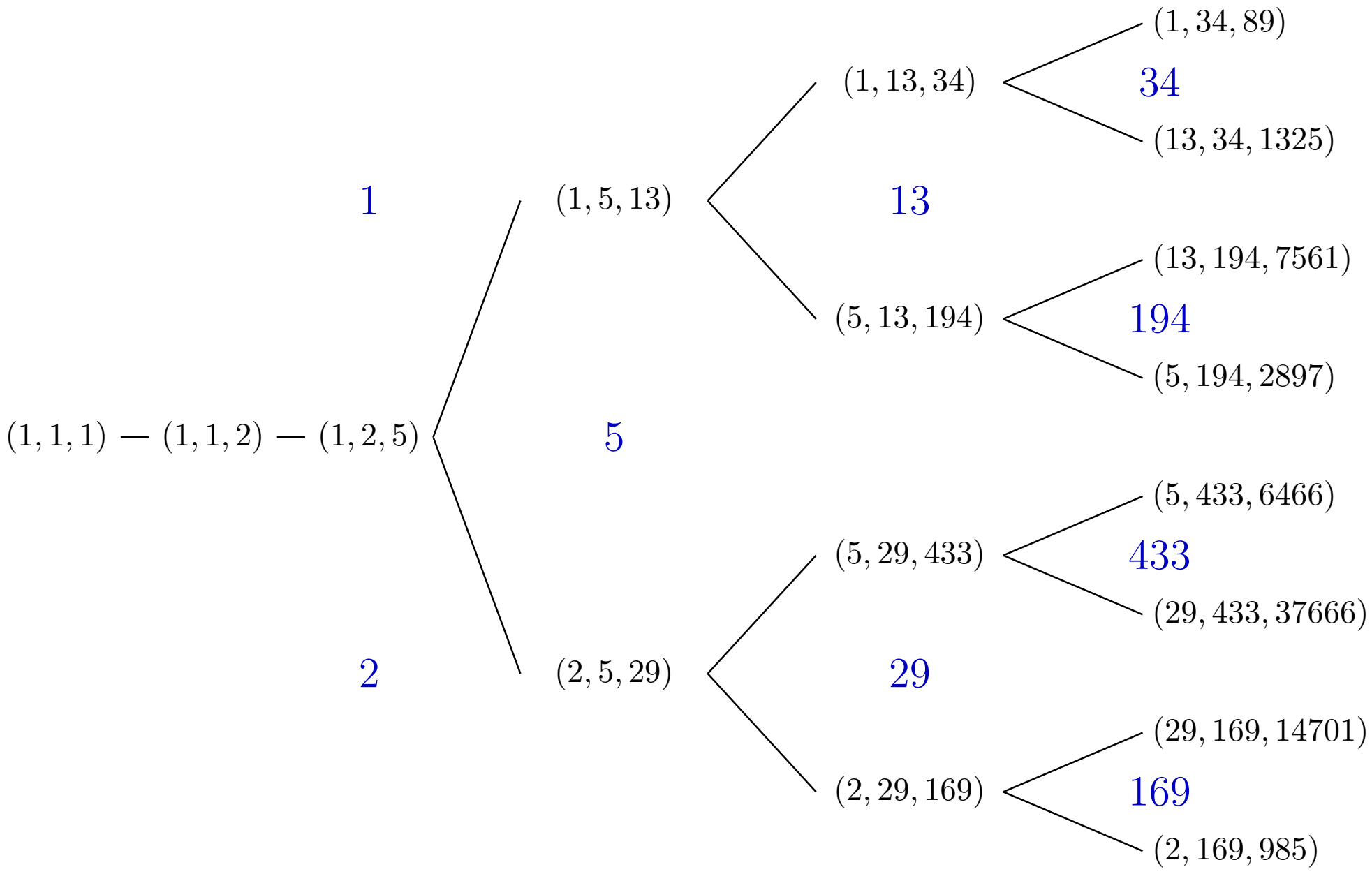

One of the best-known Diophantine equations is the Markov equation
\begin{equation}
    x^2 + y^2 + z^2 - 3xyz = 0.
    \label{eq:markov}
\end{equation}
It first arose in A.~A.~Markov's work on the minima of quadratic forms~\cite{markov1951}.
The positive integer solutions of this equation are called Markov triples, and their entries are called Markov numbers.
Every solution triple can be obtained from $(1,1,1)$ by permuting the entries and applying the transformation
\begin{equation}
    (x, y, z) \mapsto \left(x, y, 3xy - z\right) 
    = \left(x, y, \frac{x^2 + y^2}{z}\right).
    \label{eq:markov_transition}
\end{equation}
The Markov triples naturally form a tree whose edges correspond to moves of the form~\eqref{eq:markov_transition} (see Figure~\ref{fig:markofftree}).
Starting with a triple of indeterminates $(x,y,z)$ in place of $(1,1,1)$ yields a tree whose vertices are triples of rational functions in $x,y,z$.
These functions turn out to be Laurent polynomials in $x,y,z$ and are called Markov polynomials.
They first appeared in~\cite{musiker_itsara} as examples illustrating Fomin and Zelevinsky's theory of cluster algebras~\cite{fomin_zelevinsky_2002, fomin_zelevinsky_laurent, fomin_zelevinsky_2007}.
Specializing to $x=y=z=1$ gives the Markov numbers.
The first few examples are
\[
\begin{aligned}
(1,1,1) &\longrightarrow (x,y,z)\\[5pt]
(1,1,2) &\longrightarrow
\left(x,y,\frac{x^2+y^2}{z}\right)\\[5pt]
(1,2,5) &\longrightarrow
\left(x,\frac{x^2+y^2}{z},
\frac{x^4+2x^2y^2+x^2z^2+y^4}{yz^2}\right).
\end{aligned}
\]

We write $M_{\frac{a}{b}}(x,y,z)$ for the Markov polynomials, since they are naturally parametrized by reduced fractions $\frac{a}{b}\in[0,1]$ (see~\cite{evans_article}).
They have the form
\[
M_{\frac{a}{b}}(x, y, z) = 
\frac{P_{\frac{a}{b}}(x^2, y^2, z^2)}
     {x^{\,a-1}\, y^{\,b-1}\, z^{\,a+b-1}},
\]
where $P_{\frac{a}{b}}(u,v,w)$ is a homogeneous polynomial of degree $a+b-1$ and none of the variables $u$, $v$, or $w$ divides it.

As shown in~\cite{musiker_itsara}, the coefficients of the polynomials $P_{\frac{a}{b}}$ are nonnegative and have a combinatorial interpretation in terms of perfect matchings of snake graphs.

\subsection{The Newton polygon}

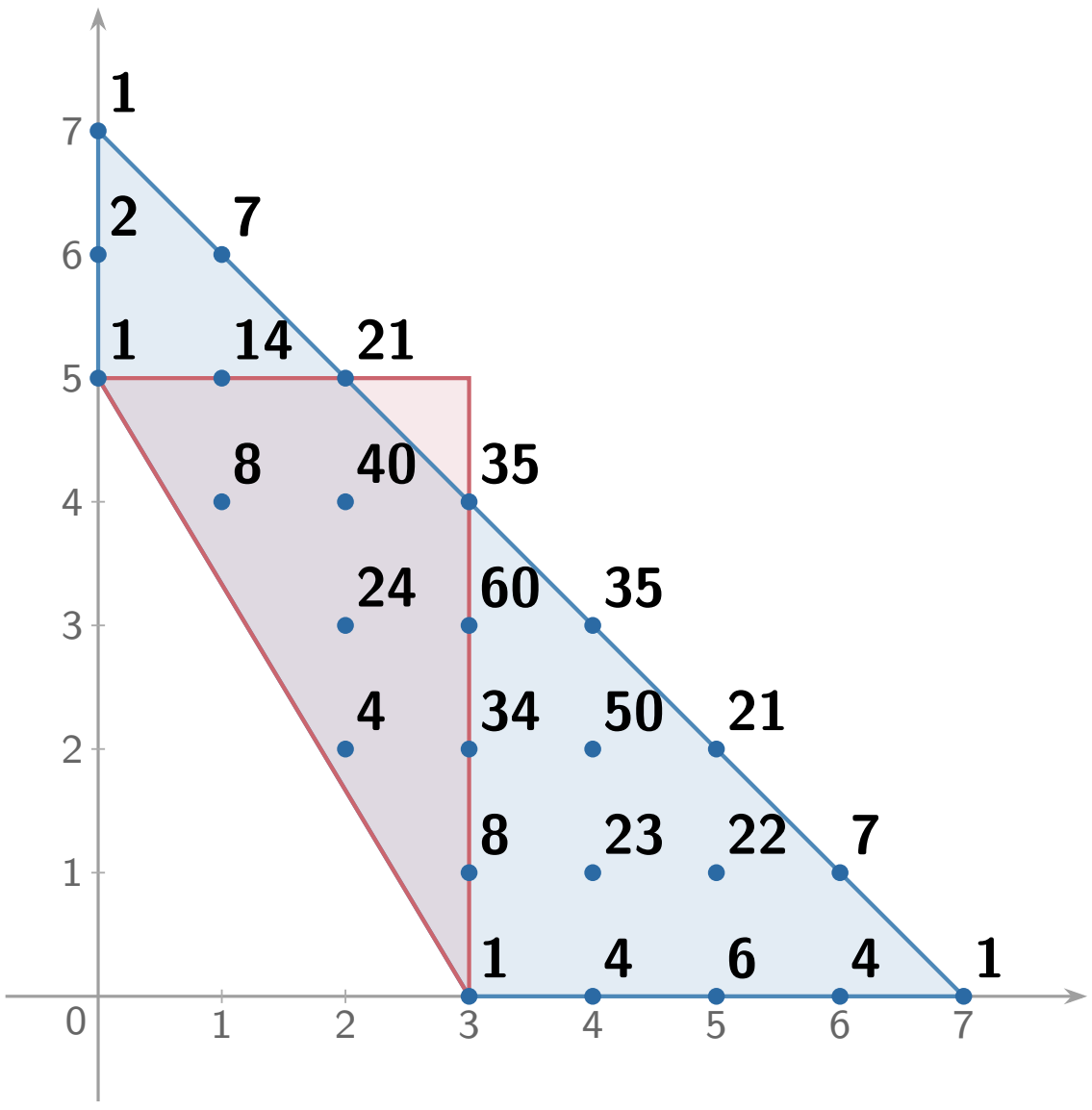
\begin{figure}[H]
    \centering
\begin{tikzpicture}[
    x=0.85cm,y=0.85cm,
    axis/.style={draw=gray!75,line width=0.6pt,
        -{Stealth[length=1.6mm,width=1.1mm]}},
    ticklabel/.style={font=\scriptsize\sffamily,text=gray!80!black,
        inner sep=2pt},
    coeff/.style={font=\small\sffamily\bfseries,
        anchor=south west,inner sep=0pt,xshift=1.8pt,yshift=3.5pt}
]
    \definecolor{newtonblue}{RGB}{77,136,184}
    \definecolor{newtonred}{RGB}{203,101,110}
    \definecolor{newtonpoint}{RGB}{43,106,164}

    \fill[newtonblue!16] (0,5) -- (0,7) -- (7,0) -- (3,0) -- cycle;
    \fill[newtonred,fill opacity=0.14] (0,5) -- (3,5) -- (3,0) -- cycle;

    \draw[axis] (-0.75,0) -- (8,0);
    \draw[axis] (0,-0.85) -- (0,8);
    \foreach \k in {1,...,7}{
        \draw[gray!65,line width=0.35pt] (\k,0.055) -- (\k,-0.055);
        \draw[gray!65,line width=0.35pt] (0.055,\k) -- (-0.055,\k);
        \node[ticklabel,below] at (\k,-0.03) {\k};
        \node[ticklabel,left] at (-0.03,\k) {\k};
    }
    \node[ticklabel,below left] at (0,0) {0};

    \draw[newtonblue,line width=0.8pt]
        (0,5) -- (0,7) -- (7,0) -- (3,0) -- cycle;
    \draw[newtonred,line width=0.8pt]
        (0,5) -- (3,5) -- (3,0) -- cycle;

    \foreach \i/\j/\c in {
        0/5/1, 0/6/2, 0/7/1,
        1/4/8, 1/5/14, 1/6/7,
        2/2/4, 2/3/24, 2/4/40, 2/5/21,
        3/0/1, 3/1/8, 3/2/34, 3/3/60, 3/4/35,
        4/0/4, 4/1/23, 4/2/50, 4/3/35,
        5/0/6, 5/1/22, 5/2/21,
        6/0/4, 6/1/7,
        7/0/1
    }{
        \fill[newtonpoint] (\i,\j) circle[radius=1.65pt];
        \node[coeff] at (\i,\j) {\c};
    }
\end{tikzpicture}
\caption{The Newton polygon $\mathcal{H}_{\frac{3}{5}}$.}
\label{fig:mnogoug}
\end{figure}

To study the polynomial \(P_{\frac{a}{b}}(u,v,w)\), it is convenient to set \(w=1\) and work with the polynomial \(P_{\frac{a}{b}}(u,v,1)\) in two variables.
Its Newton polygon \(\mathcal{H}_{\frac{a}{b}}\) is the convex hull of the points \((i,j)\in\mathbb{Z}^2\) corresponding to the nonzero terms \(c_{ij}u^iv^j\) of \(P_{\frac{a}{b}}(u,v,1)\).
We assign to each point \((i,j)\) in the support of this polynomial the weight \(c_{ij}\) (see Figure~\ref{fig:mnogoug} for an example).

Evans, Veselov, and Winn~\cite{evans_article} proved that \(\mathcal{H}_{\frac{a}{b}}\) is the convex hull of the points \((a,0)\), \((0,b)\), \((a+b-1,0)\), and \((0,a+b-1)\).

The main result of this paper is the following theorem, conjectured in~\cite{evans_article}.

\begin{theorem}\label{th:main}
Let \(a,b\in\mathbb N\) be coprime, with \(a\le b\).
In the polynomial \(P_{\frac{a}{b}}(u,v,1)\), the coefficient of \(u^iv^j\) is divisible by \(4\) whenever \(i<a\) and \(j<b\).
\end{theorem}

In terms of the polygon \(\mathcal{H}_{\frac{a}{b}}\), the theorem says that all lattice points inside the triangle
\[
\Delta_{\frac{a}{b}}=\left\{(i,j)\in\mathbb{Z}^2:0<i<a,\;0<j<b,\;\frac{i}{a}+\frac{j}{b}>1\right\}
\]
have weights divisible by \(4\).
We call \(\Delta_{\frac{a}{b}}\) the critical triangle (see Figure~\ref{fig:mnogoug} for an example).

The proof of Theorem~\ref{th:main} uses the generalized Cohn matrices introduced in~\cite{evans_article}.

\section{Conway's topograph and the Cohn tree}

Conway's topograph is a classical tool for visualizing Markov numbers~\cite{evans_article, spalding_veselov_2017}.
Conway originally introduced this construction to study the values of binary quadratic forms on the integer lattice $\Z^2$ (see~\cite{conway1997}).

A Conway topograph is an infinite rooted trivalent tree embedded in the plane, dividing it into regions.
Each region carries a label. To each vertex we associate the triple of labels of the regions that meet there.

\begin{figure}[H]
    \centering
    \begin{tikzpicture}[scale=1.2]
        \tikzset{
            every path/.style={},
            farey arrow/.style={
                draw=black,
                line width=0.6pt,
                arrows={-{Stealth[length=2.5mm,width=1.8mm]}},
                tips=true
            }
        }

        \draw[farey arrow] (0,-1.5) -- (0,0);
        \draw[farey arrow] (0,0) -- (-1.25,1.3);
        \draw[farey arrow] (0,0) -- (1.25,1.3);

        \node at (-0.8,-0.2) {$\dfrac{a}{b}$};
        \node at (0.8,-0.2) {$\dfrac{c}{d}$};
        \node at (0,1.1) {$\dfrac{a+c}{b+d}$};
    \end{tikzpicture}
    \caption{Construction of Conway's topograph from the Farey tree.}
    \label{fig:farey-mediant}
\end{figure}
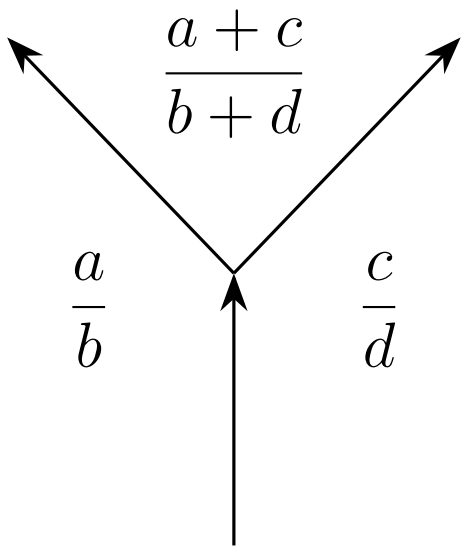

The simplest Conway topograph is constructed from the Farey tree.
Its labels are reduced fractions $\frac{a}{b}\in[0,1]$.
Neighboring fractions in the Farey tree, that is, fractions $\frac{a}{b},\frac{c}{d}$ satisfying $bc-ad=1$, label adjacent regions of the topograph.
Each new label is the mediant of the two preceding fractions (see Figure~\ref{fig:farey-mediant}).

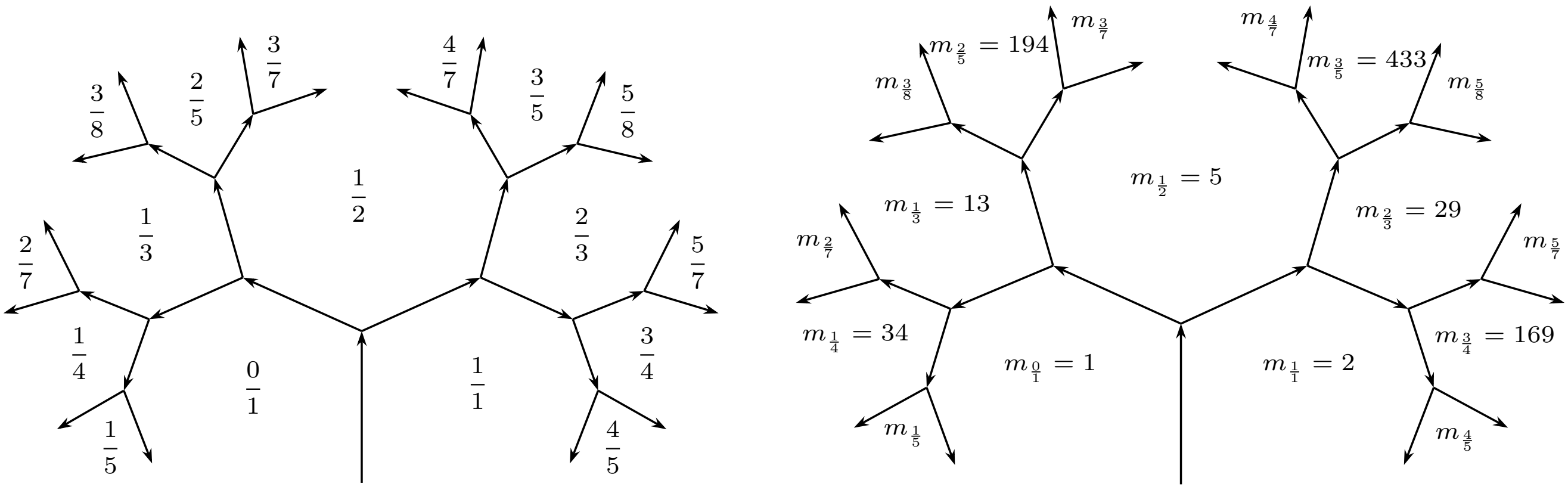
\begin{figure}[H]
    \centering
    \resizebox{\linewidth}{!}{\begin{tikzpicture}[
    x=0.015cm, y=-0.015cm,
    topoarrow/.style={draw=black,line width=0.6pt,
        -{Stealth[length=1.5mm,width=1mm]},tips=true},
    topolabel/.style={inner sep=0pt,font=\fontsize{7}{9}\selectfont},
    fareylabel/.style={topolabel},
    markovlabel/.style={topolabel}
]
    \draw[topoarrow] (298,357) -- (298,255);
    \draw[topoarrow] (298,255) -- (218,219);
    \draw[topoarrow] (298,255) -- (378,219);
    \draw[topoarrow] (218,219) -- (199,152);
    \draw[topoarrow] (218,219) -- (155,247);
    \draw[topoarrow] (378,219) -- (396,152);
    \draw[topoarrow] (378,219) -- (440,247);
    \draw[topoarrow] (199,152) -- (154,129);
    \draw[topoarrow] (199,152) -- (225,109);
    \draw[topoarrow] (155,247) -- (108,228);
    \draw[topoarrow] (155,247) -- (138,295);
    \draw[topoarrow] (396,152) -- (371,109);
    \draw[topoarrow] (396,152) -- (443,129);
    \draw[topoarrow] (440,247) -- (488,228);
    \draw[topoarrow] (440,247) -- (457,295);
    \draw[topoarrow] (154,129) -- (103,141);
    \draw[topoarrow] (154,129) -- (134,80);
    \draw[topoarrow] (225,109) -- (216,57);
    \draw[topoarrow] (225,109) -- (275,92);
    \draw[topoarrow] (108,228) -- (57,243);
    \draw[topoarrow] (108,228) -- (84,180);
    \draw[topoarrow] (138,295) -- (93,321);
    \draw[topoarrow] (138,295) -- (157,344);
    \draw[topoarrow] (371,109) -- (321,92);
    \draw[topoarrow] (371,109) -- (380,57);
    \draw[topoarrow] (443,129) -- (462,80);
    \draw[topoarrow] (443,129) -- (494,141);
    \draw[topoarrow] (488,228) -- (512,180);
    \draw[topoarrow] (488,228) -- (538,243);
    \draw[topoarrow] (457,295) -- (438,344);
    \draw[topoarrow] (457,295) -- (503,321);
    \draw[topoarrow] (849,358) -- (849,250);
    \draw[topoarrow] (849,250) -- (763,211);
    \draw[topoarrow] (849,250) -- (934,211);
    \draw[topoarrow] (763,211) -- (742,139);
    \draw[topoarrow] (763,211) -- (694,240);
    \draw[topoarrow] (934,211) -- (955,139);
    \draw[topoarrow] (934,211) -- (1002,240);
    \draw[topoarrow] (742,139) -- (694,115);
    \draw[topoarrow] (742,139) -- (770,92);
    \draw[topoarrow] (694,240) -- (646,220);
    \draw[topoarrow] (694,240) -- (678,293);
    \draw[topoarrow] (955,139) -- (926,92);
    \draw[topoarrow] (955,139) -- (1003,115);
    \draw[topoarrow] (1002,240) -- (1051,220);
    \draw[topoarrow] (1002,240) -- (1019,293);
    \draw[topoarrow] (694,115) -- (639,127);
    \draw[topoarrow] (694,115) -- (673,61);
    \draw[topoarrow] (770,92) -- (761,36);
    \draw[topoarrow] (770,92) -- (824,74);
    \draw[topoarrow] (646,220) -- (590,236);
    \draw[topoarrow] (646,220) -- (619,169);
    \draw[topoarrow] (678,293) -- (629,320);
    \draw[topoarrow] (678,293) -- (697,345);
    \draw[topoarrow] (926,92) -- (873,74);
    \draw[topoarrow] (926,92) -- (936,36);
    \draw[topoarrow] (1003,115) -- (1024,61);
    \draw[topoarrow] (1003,115) -- (1058,127);
    \draw[topoarrow] (1051,220) -- (1078,169);
    \draw[topoarrow] (1051,220) -- (1107,236);
    \draw[topoarrow] (1019,293) -- (999,345);
    \draw[topoarrow] (1019,293) -- (1069,320);

    \node[fareylabel] at (225,293) {$\dfrac{0}{1}$};
    \node[fareylabel] at (376,290) {$\dfrac{1}{1}$};
    \node[fareylabel] at (296,164) {$\dfrac{1}{2}$};
    \node[fareylabel] at (153,190) {$\dfrac{1}{3}$};
    \node[fareylabel] at (446,190) {$\dfrac{2}{3}$};
    \node[fareylabel] at (108,270) {$\dfrac{1}{4}$};
    \node[fareylabel] at (490,270) {$\dfrac{3}{4}$};
    \node[fareylabel] at (187,99) {$\dfrac{2}{5}$};
    \node[fareylabel] at (416,96) {$\dfrac{3}{5}$};
    \node[fareylabel] at (72,209) {$\dfrac{2}{7}$};
    \node[fareylabel] at (524,209) {$\dfrac{5}{7}$};
    \node[fareylabel] at (129,333) {$\dfrac{1}{5}$};
    \node[fareylabel] at (467,333) {$\dfrac{4}{5}$};
    \node[fareylabel] at (120,107) {$\dfrac{3}{8}$};
    \node[fareylabel] at (477,107) {$\dfrac{5}{8}$};
    \node[fareylabel] at (239,74) {$\dfrac{3}{7}$};
    \node[fareylabel] at (357,74) {$\dfrac{4}{7}$};

    \node[markovlabel] at (761,280) {$m_{\scalebox{0.75}{$\scriptstyle\frac{0}{1}$}}=1$};
    \node[markovlabel] at (935,280) {$m_{\scalebox{0.75}{$\scriptstyle\frac{1}{1}$}}=2$};
    \node[markovlabel] at (846,155) {$m_{\scalebox{0.75}{$\scriptstyle\frac{1}{2}$}}=5$};
    \node[markovlabel] at (685,173) {$m_{\scalebox{0.75}{$\scriptstyle\frac{1}{3}$}}=13$};
    \node[markovlabel] at (1002,177) {$m_{\scalebox{0.75}{$\scriptstyle\frac{2}{3}$}}=29$};
    \node[markovlabel] at (630,260) {$m_{\scalebox{0.75}{$\scriptstyle\frac{1}{4}$}}=34$};
    \node[markovlabel] at (1060,261) {$m_{\scalebox{0.75}{$\scriptstyle\frac{3}{4}$}}=169$};
    \node[markovlabel] at (720,66) {$m_{\scalebox{0.75}{$\scriptstyle\frac{2}{5}$}}=194$};
    \node[markovlabel] at (974,76) {$m_{\scalebox{0.75}{$\scriptstyle\frac{3}{5}$}}=433$};
    \node[markovlabel] at (604,198) {$m_{\scalebox{0.75}{$\scriptstyle\frac{2}{7}$}}$};
    \node[markovlabel] at (1093,199) {$m_{\scalebox{0.75}{$\scriptstyle\frac{5}{7}$}}$};
    \node[markovlabel] at (663,325) {$m_{\scalebox{0.75}{$\scriptstyle\frac{1}{5}$}}$};
    \node[markovlabel] at (1034,328) {$m_{\scalebox{0.75}{$\scriptstyle\frac{4}{5}$}}$};
    \node[markovlabel] at (657,92) {$m_{\scalebox{0.75}{$\scriptstyle\frac{3}{8}$}}$};
    \node[markovlabel] at (1042,92) {$m_{\scalebox{0.75}{$\scriptstyle\frac{5}{8}$}}$};
    \node[markovlabel] at (789,51) {$m_{\scalebox{0.75}{$\scriptstyle\frac{3}{7}$}}$};
    \node[markovlabel] at (903,49) {$m_{\scalebox{0.75}{$\scriptstyle\frac{4}{7}$}}$};
\end{tikzpicture}
    }
    \caption{Conway topographs of rational numbers and Markov numbers.}
    \label{fig:racional}
\end{figure}

Starting with the pair $\left(\frac{0}{1},\frac{1}{1}\right)$, we obtain every reduced fraction in the interval $[0,1]$ as a label.
The resulting topograph, shown in Figure~\ref{fig:racional}, gives a natural parametrization of all Markov numbers.

\begin{figure}[H]
    \centering
    \begin{tikzpicture}[
        line width=0.6pt,
        >={Stealth[length=2.5mm,width=1.8mm]}
    ]
        \coordinate (A) at (0,0);
        \coordinate (B) at (0,2);

        \draw[->] (A) -- (B);

        \draw[->] (B) -- ++(135:2);
        \draw[->] (B) -- ++(45:2);

        \draw[<-] (A) -- ++(225:2);
        \draw[<-] (A) -- ++(315:2);

        \node at (-0.6,1) {$x$};
        \node at (0.6,1) {$y$};
        \node at (0,-1.2) {$z$};
        \node at (0,3.2) {$\dfrac{x^2+y^2}{z}$};
    \end{tikzpicture}
    \caption{The rule for constructing Conway's topograph of Markov numbers.}
    \label{fig:mar}
\end{figure}
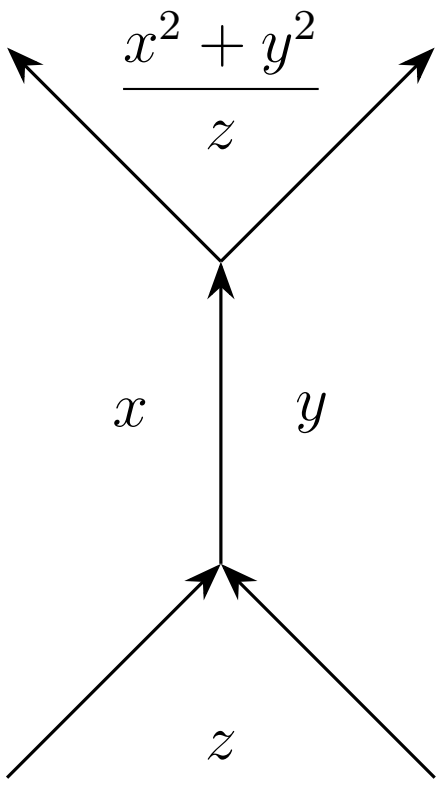

To obtain this parametrization, we construct the topograph of Markov numbers, starting from the triple $(1,2,5)$.
If three regions labeled $x,y,z$ meet at a vertex, then $x,y,z$ satisfy the Markov equation~\eqref{eq:markov}.
On crossing the edge separating the regions labeled $x$ and $y$, we replace $z$ by
$z'=\frac{x^2+y^2}{z}$ (see Figure~\ref{fig:mar}).

Repeated application of this transformation yields all Markov numbers.
Superimposing the two topographs gives the parametrization of Markov numbers by fractions $\rho\in[0,1]$.

\begin{figure}[H]
    \centering
    \resizebox{\linewidth}{!}{\begin{tikzpicture}[
    x=0.015cm, y=-0.015cm,
    topoarrow/.style={draw=black,line width=0.6pt,
        -{Stealth[length=1.5mm,width=1mm]},tips=true},
    topolabel/.style={inner sep=0pt,font=\fontsize{7}{9}\selectfont},
    fareylabel/.style={topolabel},
    markovlabel/.style={topolabel}
]
    \draw[topoarrow] (298,357) -- (298,255);
    \draw[topoarrow] (298,255) -- (218,219);
    \draw[topoarrow] (298,255) -- (378,219);
    \draw[topoarrow] (218,219) -- (199,152);
    \draw[topoarrow] (218,219) -- (155,247);
    \draw[topoarrow] (378,219) -- (396,152);
    \draw[topoarrow] (378,219) -- (440,247);
    \draw[topoarrow] (199,152) -- (154,129);
    \draw[topoarrow] (199,152) -- (225,109);
    \draw[topoarrow] (155,247) -- (108,228);
    \draw[topoarrow] (155,247) -- (138,295);
    \draw[topoarrow] (396,152) -- (371,109);
    \draw[topoarrow] (396,152) -- (443,129);
    \draw[topoarrow] (440,247) -- (488,228);
    \draw[topoarrow] (440,247) -- (457,295);
    \draw[topoarrow] (154,129) -- (103,141);
    \draw[topoarrow] (154,129) -- (134,80);
    \draw[topoarrow] (225,109) -- (216,57);
    \draw[topoarrow] (225,109) -- (275,92);
    \draw[topoarrow] (108,228) -- (57,243);
    \draw[topoarrow] (108,228) -- (84,180);
    \draw[topoarrow] (138,295) -- (93,321);
    \draw[topoarrow] (138,295) -- (157,344);
    \draw[topoarrow] (371,109) -- (321,92);
    \draw[topoarrow] (371,109) -- (380,57);
    \draw[topoarrow] (443,129) -- (462,80);
    \draw[topoarrow] (443,129) -- (494,141);
    \draw[topoarrow] (488,228) -- (512,180);
    \draw[topoarrow] (488,228) -- (538,243);
    \draw[topoarrow] (457,295) -- (438,344);
    \draw[topoarrow] (457,295) -- (503,321);
    \draw[topoarrow] (849,358) -- (849,250);
    \draw[topoarrow] (849,250) -- (763,211);
    \draw[topoarrow] (849,250) -- (934,211);
    \draw[topoarrow] (763,211) -- (742,139);
    \draw[topoarrow] (763,211) -- (694,240);
    \draw[topoarrow] (934,211) -- (955,139);
    \draw[topoarrow] (934,211) -- (1002,240);
    \draw[topoarrow] (742,139) -- (694,115);
    \draw[topoarrow] (742,139) -- (770,92);
    \draw[topoarrow] (694,240) -- (646,220);
    \draw[topoarrow] (694,240) -- (678,293);
    \draw[topoarrow] (955,139) -- (926,92);
    \draw[topoarrow] (955,139) -- (1003,115);
    \draw[topoarrow] (1002,240) -- (1051,220);
    \draw[topoarrow] (1002,240) -- (1019,293);
    \draw[topoarrow] (694,115) -- (639,127);
    \draw[topoarrow] (694,115) -- (673,61);
    \draw[topoarrow] (770,92) -- (761,36);
    \draw[topoarrow] (770,92) -- (824,74);
    \draw[topoarrow] (646,220) -- (590,236);
    \draw[topoarrow] (646,220) -- (619,169);
    \draw[topoarrow] (678,293) -- (629,320);
    \draw[topoarrow] (678,293) -- (697,345);
    \draw[topoarrow] (926,92) -- (873,74);
    \draw[topoarrow] (926,92) -- (936,36);
    \draw[topoarrow] (1003,115) -- (1024,61);
    \draw[topoarrow] (1003,115) -- (1058,127);
    \draw[topoarrow] (1051,220) -- (1078,169);
    \draw[topoarrow] (1051,220) -- (1107,236);
    \draw[topoarrow] (1019,293) -- (999,345);
    \draw[topoarrow] (1019,293) -- (1069,320);

    \node[fareylabel] at (225,293) {$\dfrac{0}{1}$};
    \node[fareylabel] at (376,290) {$\dfrac{1}{1}$};
    \node[fareylabel] at (296,164) {$\dfrac{1}{2}$};
    \node[fareylabel] at (153,190) {$\dfrac{1}{3}$};
    \node[fareylabel] at (446,190) {$\dfrac{2}{3}$};
    \node[fareylabel] at (108,270) {$\dfrac{1}{4}$};
    \node[fareylabel] at (490,270) {$\dfrac{3}{4}$};
    \node[fareylabel] at (187,99) {$\dfrac{2}{5}$};
    \node[fareylabel] at (416,96) {$\dfrac{3}{5}$};
    \node[fareylabel] at (72,209) {$\dfrac{2}{7}$};
    \node[fareylabel] at (524,209) {$\dfrac{5}{7}$};
    \node[fareylabel] at (129,333) {$\dfrac{1}{5}$};
    \node[fareylabel] at (467,333) {$\dfrac{4}{5}$};
    \node[fareylabel] at (120,107) {$\dfrac{3}{8}$};
    \node[fareylabel] at (477,107) {$\dfrac{5}{8}$};
    \node[fareylabel] at (239,74) {$\dfrac{3}{7}$};
    \node[fareylabel] at (357,74) {$\dfrac{4}{7}$};

    \node[markovlabel] at (761,280) {$M_{\scalebox{0.75}{$\scriptstyle\frac{0}{1}$}}=x$};
    \node[markovlabel] at (935,280) {$M_{\scalebox{0.75}{$\scriptstyle\frac{1}{1}$}}=\dfrac{x^2+y^2}{z}$};
    \node[markovlabel] at (848,158) {\scalebox{0.84}{$M_{\scalebox{0.75}{$\scriptstyle\frac{1}{2}$}}=\frac{x^4+2x^2y^2+x^2z^2+y^4}{yz^2}$}};
    \node[markovlabel] at (685,173) {$M_{\scalebox{0.75}{$\scriptstyle\frac{1}{3}$}}$};
    \node[markovlabel] at (1002,177) {$M_{\scalebox{0.75}{$\scriptstyle\frac{2}{3}$}}$};
    \node[markovlabel] at (630,260) {$M_{\scalebox{0.75}{$\scriptstyle\frac{1}{4}$}}$};
    \node[markovlabel] at (1060,261) {$M_{\scalebox{0.75}{$\scriptstyle\frac{3}{4}$}}$};
    \node[markovlabel] at (723,83) {$M_{\scalebox{0.75}{$\scriptstyle\frac{2}{5}$}}$};
    \node[markovlabel] at (975,83) {$M_{\scalebox{0.75}{$\scriptstyle\frac{3}{5}$}}$};
    \node[markovlabel] at (604,198) {$M_{\scalebox{0.75}{$\scriptstyle\frac{2}{7}$}}$};
    \node[markovlabel] at (1093,199) {$M_{\scalebox{0.75}{$\scriptstyle\frac{5}{7}$}}$};
    \node[markovlabel] at (663,325) {$M_{\scalebox{0.75}{$\scriptstyle\frac{1}{5}$}}$};
    \node[markovlabel] at (1034,328) {$M_{\scalebox{0.75}{$\scriptstyle\frac{4}{5}$}}$};
    \node[markovlabel] at (657,92) {$M_{\scalebox{0.75}{$\scriptstyle\frac{3}{8}$}}$};
    \node[markovlabel] at (1042,92) {$M_{\scalebox{0.75}{$\scriptstyle\frac{5}{8}$}}$};
    \node[markovlabel] at (789,51) {$M_{\scalebox{0.75}{$\scriptstyle\frac{3}{7}$}}$};
    \node[markovlabel] at (903,49) {$M_{\scalebox{0.75}{$\scriptstyle\frac{4}{7}$}}$};
\end{tikzpicture}
    }
    \caption{Conway topographs of rational numbers and Markov polynomials.}
    \label{fig:racional2}
\end{figure}
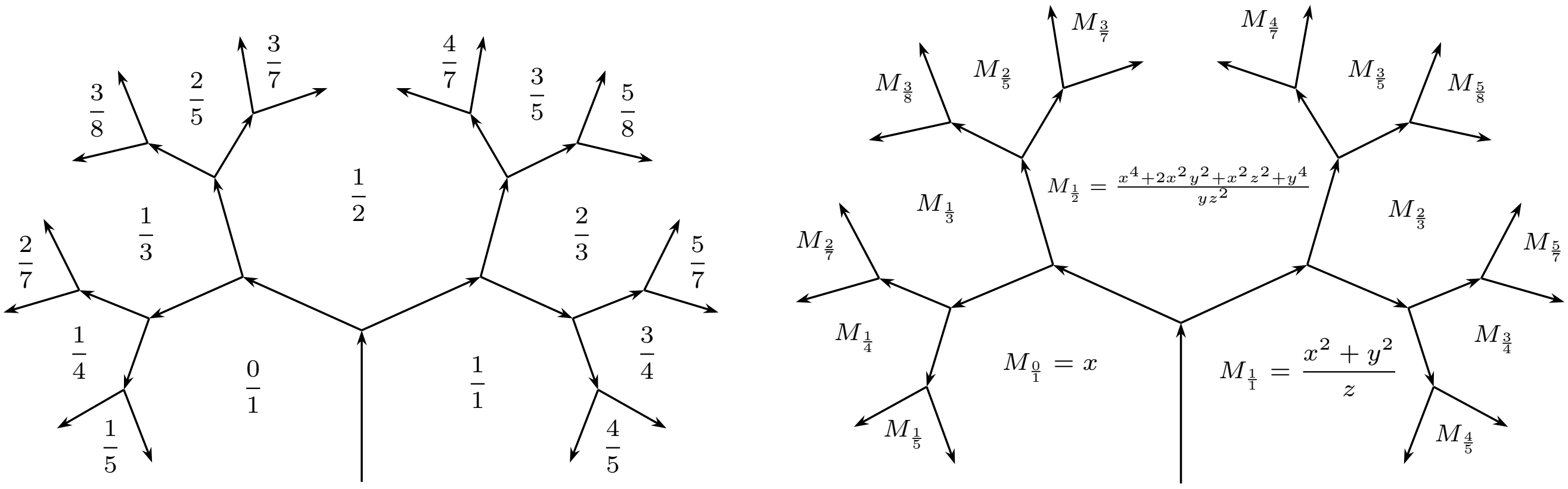

Replacing the initial triple $(1,2,5)$ by the triple of Laurent polynomials
\[
\left(x,\frac{x^2+y^2}{z},\frac{x^4+2x^2y^2+x^2z^2+y^4}{yz^2}\right)
\]
and retaining the labeling rule $z'=\frac{x^2+y^2}{z}$ turns the topograph of Markov triples into the topograph of Markov polynomials.
For a rational number $\rho\in[0,1]$, let $M_\rho(x,y,z)$ denote the Markov polynomial corresponding to $\rho$ on the topograph of Farey fractions (see Figure~\ref{fig:racional2}).

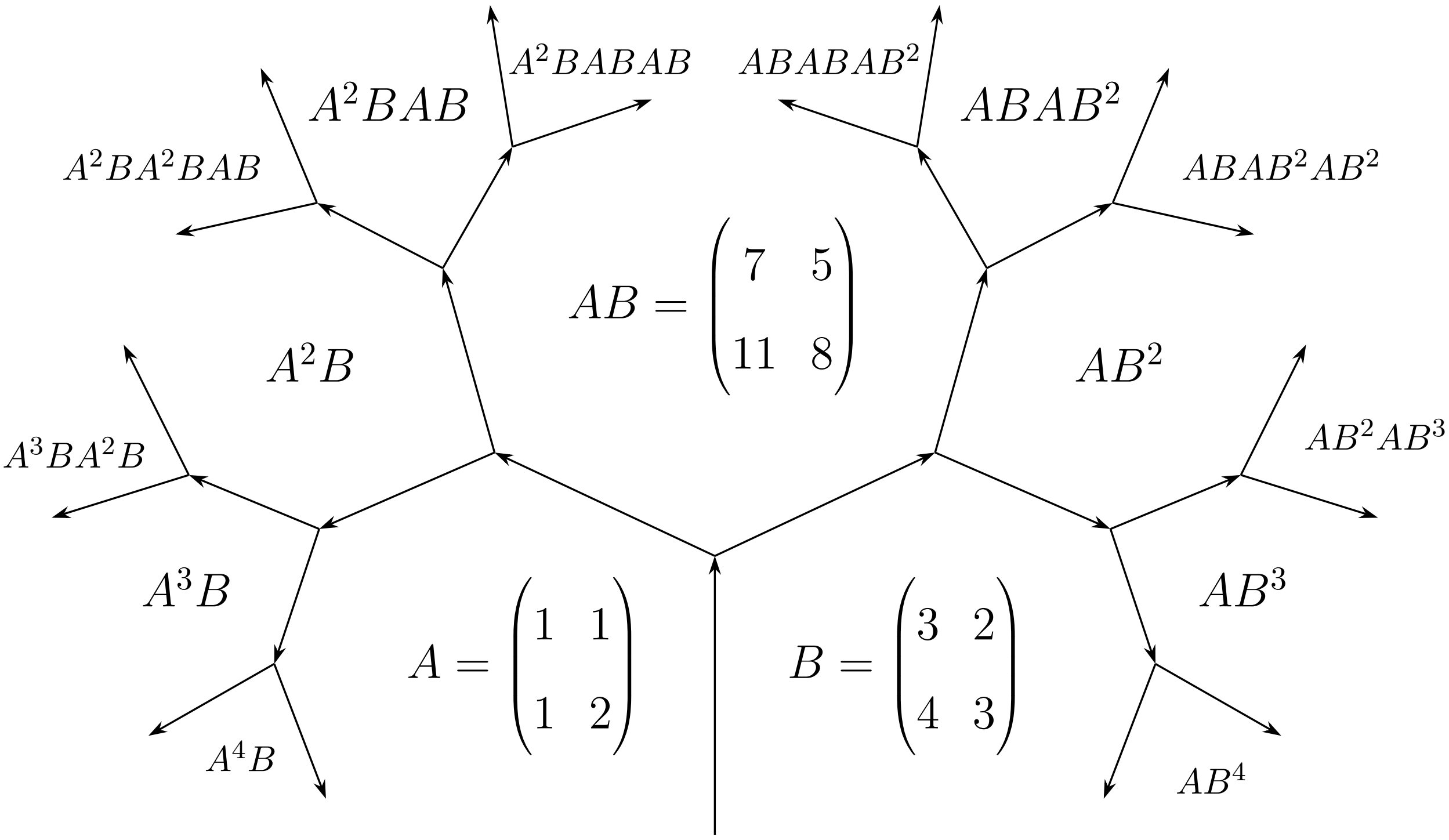
\begin{figure}[H]
    \centering
    \resizebox{0.95\textwidth}{!}{\begin{tikzpicture}[
    x=0.024cm, y=-0.024cm,
    line width=0.6pt,
    >={Stealth[length=2mm,width=1.3mm]},
    mainlabel/.style={font=\large,inner sep=0pt},
    outerlabel/.style={font=\small,inner sep=0pt}
]
    \coordinate (O)  at (340,271);
    \coordinate (L)  at (242,225);
    \coordinate (LU) at (219,143);
    \coordinate (LD) at (164,259);
    \coordinate (LUL) at (163,114);
    \coordinate (LUR) at (250,89);
    \coordinate (LDL) at (106,235);
    \coordinate (LDR) at (144,319);
    \coordinate (R)  at (438,225);
    \coordinate (RU) at (461,143);
    \coordinate (RD) at (516,259);
    \coordinate (RUR) at (517,114);
    \coordinate (RUL) at (430,89);
    \coordinate (RDR) at (574,235);
    \coordinate (RDL) at (536,319);

    \draw[->] (340,395) -- (O);
    \draw[->] (O) -- (L);
    \draw[->] (O) -- (R);
    \draw[->] (L) -- (LU);
    \draw[->] (L) -- (LD);
    \draw[->] (R) -- (RU);
    \draw[->] (R) -- (RD);
    \draw[->] (LU) -- (LUL);
    \draw[->] (LU) -- (LUR);
    \draw[->] (LD) -- (LDL);
    \draw[->] (LD) -- (LDR);
    \draw[->] (RU) -- (RUL);
    \draw[->] (RU) -- (RUR);
    \draw[->] (RD) -- (RDL);
    \draw[->] (RD) -- (RDR);

    \draw[->] (LUL) -- (100,128);
    \draw[->] (LUL) -- (138,54);
    \draw[->] (LUR) -- (240,26);
    \draw[->] (LUR) -- (312,68);
    \draw[->] (LDL) -- (45,254);
    \draw[->] (LDL) -- (77,177);
    \draw[->] (LDR) -- (88,351);
    \draw[->] (LDR) -- (167,379);
    \draw[->] (RUR) -- (580,128);
    \draw[->] (RUR) -- (542,54);
    \draw[->] (RUL) -- (440,26);
    \draw[->] (RUL) -- (368,68);
    \draw[->] (RDR) -- (635,254);
    \draw[->] (RDR) -- (603,177);
    \draw[->] (RDL) -- (592,351);
    \draw[->] (RDL) -- (513,379);

    \node[mainlabel] at (255,320) {$A=\begin{pmatrix}1&1\\1&2\end{pmatrix}$};
    \node[mainlabel] at (425,320) {$B=\begin{pmatrix}3&2\\4&3\end{pmatrix}$};
    \node[mainlabel] at (340,160) {$AB=\begin{pmatrix}7&5\\11&8\end{pmatrix}$};

    \node[mainlabel] at (160,185) {$A^2B$};
    \node[mainlabel] at (520,185) {$AB^2$};
    \node[mainlabel] at (105,285) {$A^3B$};
    \node[mainlabel] at (575,285) {$AB^3$};
    \node[mainlabel] at (195,69) {$A^2BAB$};
    \node[mainlabel] at (485,69) {$ABAB^2$};

    \node[outerlabel] at (94,97) {$A^2BA^2BAB$};
    \node[outerlabel] at (289,50) {$A^2BABAB$};
\node[outerlabel] at (391,50) {$ABABAB^2$};
\node[outerlabel] at (592,97) {$ABAB^2AB^2$};
    \node[outerlabel] at (55,225) {$A^3BA^2B$};
\node[outerlabel] at (634,217) {$AB^2AB^3$};
    \node[outerlabel] at (129,360) {$A^4B$};
\node[outerlabel] at (561,370) {$AB^4$};
\end{tikzpicture}
    }
    \caption{The Cohn tree of integer matrices.}
    \label{fig:cohn}
\end{figure}

Cohn matrices provide a convenient way to compute the map $\rho\mapsto m_\rho$.
They are defined by the rules
\[
C_{\frac{0}{1}}=
\begin{pmatrix}
1 & 1\\
1 & 2
\end{pmatrix},
\quad
C_{\frac{1}{1}}=
\begin{pmatrix}
3 & 2\\
4 & 3
\end{pmatrix},
\quad
C_{\frac{a+c}{b+d}}=
C_{\frac{a}{b}}C_{\frac{c}{d}},
\]
where the last rule applies to pairs of neighboring fractions in the Farey tree.
These rules give the tree of Cohn matrices shown in Figure~\ref{fig:cohn}.
Cohn's two formulas for $m_\rho$~\cite{cohn1955} read
\begin{equation}
    m_\rho=\frac{1}{3}\operatorname{tr}C_\rho
    =(C_\rho)_{12}.
    \label{eq:cohn_classical}
\end{equation}

The generalized Cohn matrices introduced in~\cite{evans_article} have entries in $\Z[x,y,z]$ and are defined by
\[
A = C_{\frac{0}{1}} := \begin{pmatrix} y^2 & x \\ xy^2 & x^2 + z^2 \end{pmatrix}, \quad
B = C_{\frac{1}{1}} := \begin{pmatrix}
x^2y^2 + y^4 + y^2z^2 & x^3 + xy^2 \\
x^3y^2 + xy^4 + 2xy^2z^2 & x^4 + x^2y^2 + x^2z^2
\end{pmatrix}.
\]

Here $B=AB'$, where
\[
B' = C_{\frac{1}{0}} := \begin{pmatrix}
y^2 + z^2 & x \\
xy^2 & x^2
\end{pmatrix}.
\]

The choice of $A$ and $B$ is motivated by the fact that an analogue of formula~\eqref{eq:cohn_classical} holds for generalized Cohn matrices and Markov polynomials.

\begin{figure}[H]
    \centering
    \resizebox{0.665\textwidth}{!}{\begin{tikzpicture}[
        line width=0.6pt,
        >={Stealth[length=2mm,width=1.3mm]}
    ]

        \coordinate (O) at (0,0);
        \coordinate (L) at (-2.47,2.25);
        \coordinate (R) at (2.47,2.25);

        \draw[->] (0,-2.4) -- (O);
        \draw[->] (O) -- (L);
        \draw[->] (O) -- (R);

        \draw[->] (L) -- (-5.25,2.30);
        \draw[->] (L) -- (-2.75,5.02);

        \draw[->] (R) -- (5.25,2.30);
        \draw[->] (R) -- (2.75,5.02);

        \node[font=\fontsize{36}{40}\selectfont]
            at (0,3.24) {\scalebox{1.85}{$AB$}};

        \node[font=\fontsize{23}{26}\selectfont]
            at (-4.15,3.58) {$A^2B$};

        \node[font=\fontsize{23}{26}\selectfont]
            at (4.38,3.58) {$AB^2$};

        \node[font=\footnotesize,inner sep=0pt]
            at (-3.00,-0.58)
            {\scalebox{0.88}{$
                A=
                \begin{pmatrix}
                    y^2 & x\\
                    xy^2 & x^2+z^2
                \end{pmatrix}
            $}};

        \node[anchor=west,font=\footnotesize,inner sep=0pt]
            at (0.48,-0.50)
            {\scalebox{0.88}{$
                B=
                \begin{pmatrix}
                    x^2y^2+y^4+y^2z^2 &
                    x^3+xy^2\\
                    x^3y^2+xy^4+2xy^2z^2 &
                    x^4+x^2y^2+x^2z^2
                \end{pmatrix}
            $}};

    \end{tikzpicture}}
    \caption{The topograph of generalized Cohn matrices.}
    \label{fig:cohn_tree}
\end{figure}
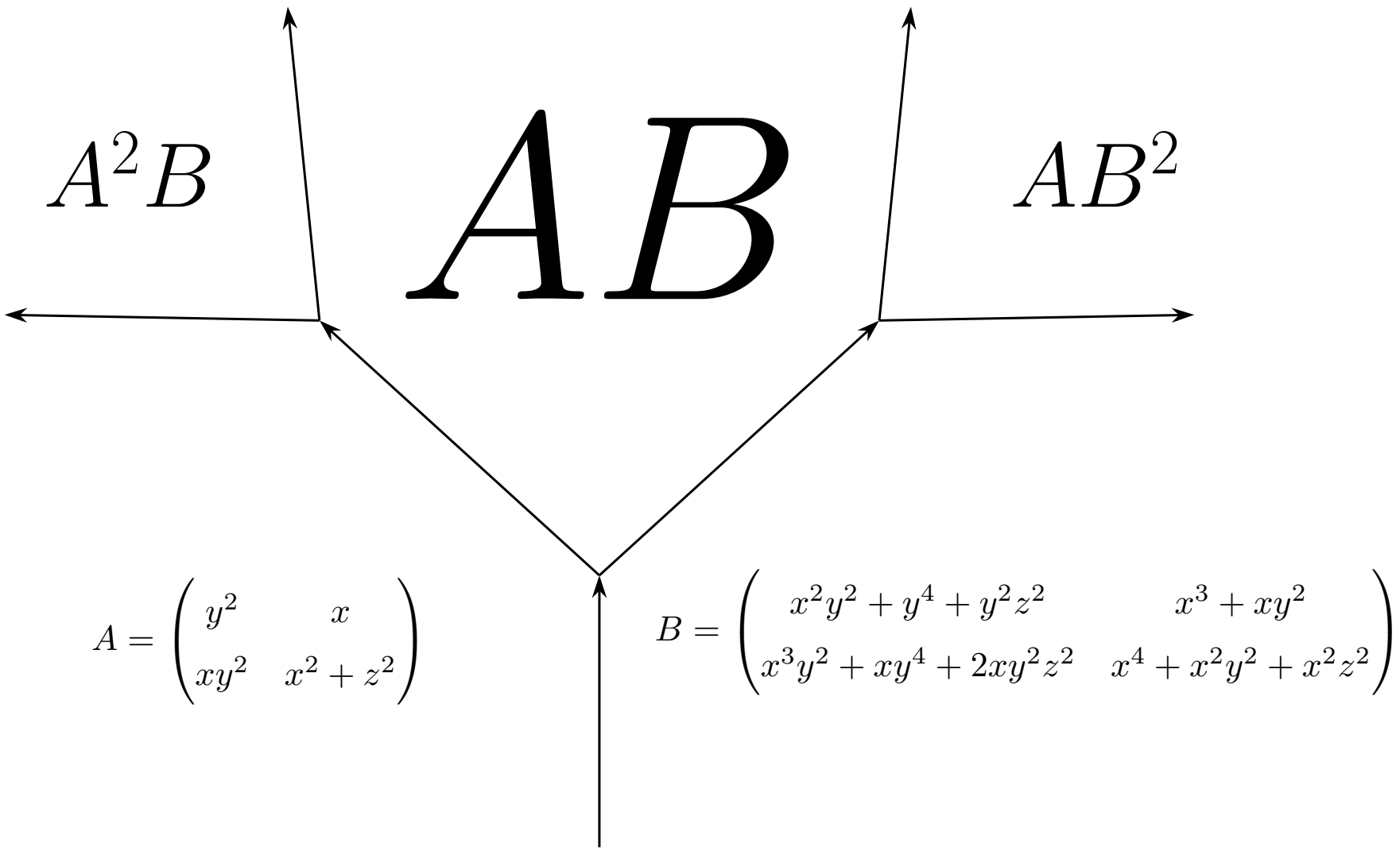

From now on, all Cohn matrices are understood to be generalized, and we omit the qualifier.
The corresponding topograph of Cohn matrices is constructed using the same matrix multiplication rule (see Figure~\ref{fig:cohn_tree}).

The following theorem, proved in~\cite{evans_dissertation}, relates Cohn matrices to the numerators of Markov polynomials.

\begin{theorem}\label{th:cohn_trace}
The numerator \(P_{\frac{a}{b}}(x^2,y^2,z^2)\) of the Markov polynomial is given in terms of Cohn matrices by
\[
P_{\frac{a}{b}}(x^2, y^2, z^2) = \frac{\operatorname{tr} C_{\frac{a}{b}}}{x^2 + y^2 + z^2} = \frac{(C_{\frac{a}{b}})_{12}}{x}.
\]
Here $C_{\frac{a}{b}}$ is the matrix corresponding to the fraction $\frac{a}{b}$ in the Cohn tree, and \((C_{\frac{a}{b}})_{12}\) is its upper right entry.
\end{theorem}

\section{Properties of Cohn matrices}

Let $\mathcal C$ denote the multiplicative monoid generated by the matrices $A=C_{\frac{0}{1}}$ and $B'=C_{\frac{1}{0}}$.

\begin{Le}\label{le:cohn_properties}
Cohn matrices have the following three properties.
\begin{enumerate}
\item[$1^\circ$] For all matrices $L,R\in\mathcal C$, we have
\[
\operatorname{tr}(L A B' R) \equiv \operatorname{tr}(L B' A R) \pmod{4}.
\] 
\item[$2^\circ$] For every reduced fraction $\frac{a}{b}\in[0,1]$, the matrix $C_{\frac{a}{b}}$ lies in $\mathcal C$ and is a product of $b$ copies of $A$ and $a$ copies of $B'$, in some order.
Moreover, the trace of any product of $b$ copies of $A$ and $a$ copies of $B'$ is a homogeneous polynomial of degree $a+b$ in $u,v,w$.
\item[$3^\circ$]
$
\operatorname{tr} C_{\frac{a}{b}} \equiv \operatorname{tr}\bigl(A^{b} B'^{\,a}\bigr) \pmod{4}.
$
\end{enumerate}
\end{Le}

\begin{proof}
$1^\circ$ Direct computation of $AB'-B'A$ gives
\[
AB' - B'A =  
\begin{pmatrix} 
0 & -2xz^2 \\ 
2xy^2z^2 & 0 
\end{pmatrix} =
2xz^2 \begin{pmatrix} 
0 & -1 \\ 
y^2 & 0 
\end{pmatrix}.
\]
We may therefore rewrite the difference of the traces as
\begin{flalign*}
&\operatorname{tr}(LAB'R) - \operatorname{tr}(LB'AR) = \operatorname{tr} (LAB'R - LB'AR) = \operatorname{tr} (L ( AB' - B'A) R)= &\\
&= \operatorname{tr}\left(L \cdot 2xz^2 \begin{psmallmatrix} 0 & -1 \\ y^2 & 0 \end{psmallmatrix} R\right) 
= 2xz^2 \operatorname{tr} \left(L \begin{psmallmatrix} 0 & -1 \\ y^2 & 0 \end{psmallmatrix} R\right) 
= 2xz^2 \operatorname{tr} \left( \begin{psmallmatrix} 0 & -1 \\ y^2 & 0 \end{psmallmatrix} RL\right).&
\end{flalign*}

It remains to show that $\operatorname{tr}\left(\begin{psmallmatrix} 0 & -1 \\ y^2 & 0 \end{psmallmatrix} RL\right)$ is divisible by $2$.
Observe that $RL\in\mathcal C$ and that
\[
B' \equiv A + z^2 E \pmod{2}.
\]
Thus, modulo $2$, the matrix $RL$ is a product of copies of $A$ and $A+z^2E$.
By the Cayley--Hamilton theorem, $A^2=\operatorname{tr}(A)A-\det(A)E$.
It follows that every product of copies of $A$ and $B'$, including $RL$, can be written modulo $2$ in the form $\alpha A+\beta E$, with $\alpha,\beta\in\Z[x,y,z]$.

We have
\[
\operatorname{tr}\left(\begin{psmallmatrix} 0 & -1 \\ y^2 & 0 \end{psmallmatrix} E \right) = 0,\qquad
\operatorname{tr}\left(\begin{psmallmatrix} 0 & -1 \\ y^2 & 0 \end{psmallmatrix} A \right)
= \operatorname{tr}\begin{psmallmatrix} -xy^2 & -x^2 - z^2 \\ y^4 & xy^2 \end{psmallmatrix} = 0.
\]
Hence $\operatorname{tr}\left(\begin{psmallmatrix} 0 & -1 \\ y^2 & 0 \end{psmallmatrix}(\alpha A+\beta E)\right)\equiv 0\pmod{2}$.
It follows that $\operatorname{tr}(LAB'R)-\operatorname{tr}(LB'AR)$ is divisible by $4$.

$2^\circ$ We prove the first assertion by induction on the number of factors in $C_{\frac{a}{b}}$.

The assertion is immediate for $C_{\frac{0}{1}}=A$ and $C_{\frac{1}{1}}=AB'$.
The induction step follows from the identity
$
C_{\frac{a+c}{b+d}}=C_{\frac{a}{b}}C_{\frac{c}{d}}.
$

For the second assertion, observe that the diagonal entries of $A$ and $B'$ are homogeneous polynomials of degree $1$ in $u,v,w$.
The upper right and lower left entries are $x$ times homogeneous polynomials in $u,v,w$ of degrees $0$ and $1$, respectively.

Since $x^2=u$, the diagonal entries of a product are again homogeneous polynomials in $u,v,w$, and the off-diagonal entries are again $x$ times homogeneous polynomials in $u,v,w$.
Multiplication by each successive matrix increases the degree of the diagonal entries by $1$.

Thus the trace of any product of $b$ copies of $A$ and $a$ copies of $B'$ is a homogeneous polynomial of degree $a+b$ in $u,v,w$.

$3^\circ$ By property $2^\circ$, the matrix $C_{\frac{a}{b}}$ is a product of $b$ copies of $A$ and $a$ copies of $B'$ in some order.
By property $1^\circ$, interchanging two adjacent factors preserves the trace modulo $4$.
Such interchanges bring the product into the form $A^bB'^a$. Hence
\[
\operatorname{tr} C_{\frac{a}{b}} \equiv \operatorname{tr}(A^b B'^a) \pmod{4}. \qedhere
\]

\end{proof}
We now turn to the central proposition.
Throughout what follows, $I(r_1,\ldots,r_n)$ denotes the ideal of $\mathbb{Z}[u,v,w]$ generated by $r_1,\ldots,r_n$.

\begin{Pred}\label{le:main}
Let $a,b\in\N$. Then
$
\operatorname{tr}(A^b B'^a) \in I(4, u^a, v^b).
$
\end{Pred}

The proof uses three auxiliary lemmas.

\begin{Le}\label{le:b1}
If $a\in\N$, then
$\operatorname{tr}(AB'^a) \in I(4,u^a,v)$.
\end{Le}

\begin{proof}
It suffices to show that the coefficients of $u^tw^{a+1-t}$ for $t=0,1,\ldots,a-1$ are divisible by $4$.
In fact, we shall show that they vanish.

Each of these monomials is independent of $v=y^2$, so we can compute its coefficient by setting $y=0$ in $A$ and $B'$.
This gives
\[
\operatorname{tr}(AB'^a)\Big|_{y=0}
=
\operatorname{tr}\left(
\begin{psmallmatrix}
0 & x\\
0 & u+w
\end{psmallmatrix}
\begin{psmallmatrix}
w & x\\
0 & u
\end{psmallmatrix}^{a}
\right)
= u^a(u+w)=u^{a+1}+u^aw.
\]
In the resulting polynomial, the coefficients of $u^tw^{a+1-t}$ vanish for $t=0,1,\ldots,a-1$.
Thus $\operatorname{tr}(AB'^a)\in I(4,u^a,v)$.
\end{proof}

\begin{Le}\label{le:a1}
For every $b\in\N$, we have
$\operatorname{tr}(A^bB') \in I(4,u,v^b)$.
\end{Le}

\begin{proof}
As in the proof of the preceding lemma, it suffices to show that the coefficients of $v^tw^{b+1-t}$ for $t=0,1,\ldots,b-1$ are divisible by $4$.
Again, we shall show that they vanish.

Each of these monomials is independent of $u=x^2$, so we can compute its coefficient by setting $x=0$ in $A$ and $B'$.
This gives
\[
\operatorname{tr}(A^bB')\Big|_{x=0}
=
\operatorname{tr}\left(
\begin{psmallmatrix}
v & 0\\
0 & w
\end{psmallmatrix}^{b}
\begin{psmallmatrix}
v+w & 0\\
0 & 0
\end{psmallmatrix}
\right)
= v^b(v+w)=v^{b+1}+v^bw.
\]
In the resulting polynomial, the coefficients of $v^tw^{b+1-t}$ vanish for $t=0,1,\ldots,b-1$.
Thus $\operatorname{tr}(A^bB')\in I(4,u,v^b)$.
\end{proof}

\begin{Le}\label{le:corner}
Let $a,b\in\N$. Then the coefficient of $u^{a-1}v^{b-1}w^2$ in $\operatorname{tr}(A^bB'^a)$ is divisible by $4$.
\end{Le}

\begin{proof}
If $a=1$, the coefficient of $v^{b-1}w^2$ is divisible by $4$ by Lemma~\ref{le:a1}.
If $b=1$, the coefficient of $u^{a-1}w^2$ is divisible by $4$ by Lemma~\ref{le:b1}.
It remains to consider the case $a,b\ge 2$.

To compute the coefficient of $w^2$ in $\operatorname{tr}(A^bB'^a)$, we write $A$ and $B'$ in the form
\[
A=
\begin{pmatrix}
v & x\\
xv & u
\end{pmatrix}
+
w\begin{pmatrix}
0 & 0\\
0 & 1
\end{pmatrix},
\quad
B'=
\begin{pmatrix}
v & x\\
xv & u
\end{pmatrix}
+
w\begin{pmatrix}
1 & 0\\
0 & 0
\end{pmatrix}.
\]

In expanding $A^bB'^a$, we select two factors from which to take the term $w\begin{psmallmatrix} 0 & 0 \\ 0 & 1 \end{psmallmatrix}$ or $w\begin{psmallmatrix} 1 & 0 \\ 0 & 0 \end{psmallmatrix}$.
From each remaining factor we take the matrix $\begin{psmallmatrix}
v & x\\
xv & u
\end{psmallmatrix}$. Its powers satisfy the identity
\[
\begin{psmallmatrix}
v & x\\
xv & u
\end{psmallmatrix}^{n}
=
(u+v)^{n-1}
\begin{psmallmatrix}
v & x\\
xv & u
\end{psmallmatrix}.
\]
The resulting coefficient of $u^{a-1}v^{b-1}w^2$ is
\[
\begin{aligned}
&(b-1)\binom{a+b-3}{a-2}
+(a-1)\binom{a+b-3}{a-1}
+\binom{b-1}{2}\binom{a+b-4}{a-3}
+\binom{a-1}{2}\binom{a+b-4}{a-1} +\\
&+(ab-2)\binom{a+b-4}{a-2}
=2(ab-2)\binom{a+b-4}{a-2}.
\end{aligned}
\]
We now account for each term in this sum.

The first term, $(b-1)\binom{a+b-3}{a-2}$, arises when we take $w\begin{psmallmatrix} 0 & 0 \\ 0 & 1 \end{psmallmatrix}$ from each of two adjacent copies of $A$.
Choosing two nonadjacent copies of $A$ gives $\binom{b-1}{2}\binom{a+b-4}{a-3}$.

Similarly, the terms $(a-1)\binom{a+b-3}{a-1}$ and $\binom{a-1}{2}\binom{a+b-4}{a-1}$ arise when we take
$w\begin{psmallmatrix} 1 & 0 \\ 0 & 0 \end{psmallmatrix}$
from each of two adjacent or two nonadjacent copies of $B'$, respectively.

The last term, $(ab-2)\binom{a+b-4}{a-2}$, arises when one of the chosen terms is
$w\begin{psmallmatrix} 0 & 0 \\ 0 & 1 \end{psmallmatrix}$ and the other is
$w\begin{psmallmatrix} 1 & 0 \\ 0 & 0 \end{psmallmatrix}$.
There are $ab$ possible choices. The two choices in which the factors are adjacent in cyclic order contribute zero.

It remains to show that the resulting expression is divisible by $4$.
If $ab$ is even, then $ab-2$ is even, so the expression is divisible by $4$.
If $ab$ is odd, then both $a$ and $b$ are odd. Hence $a+b-4$ is even and $a-2$ is odd.
The binomial coefficient $\binom{a+b-4}{a-2}$ is therefore even, so the expression is again divisible by $4$.
\end{proof}

\begin{proof}[Proof of Proposition~\ref{le:main}]
We proceed by induction on $a+b$.

The base cases are $a=0$, $a=1$, $b=0$, and $b=1$.

If $a=0$, then $u^a=u^0=1$, so the ideal $I(4,u^a,v^b)$ contains $1$ and is the whole ring $\Z[u,v,w]$.
Thus $\operatorname{tr}(A^bB'^0)=\operatorname{tr}(A^b)$ belongs to this ideal.

If $b=0$, then $v^b=v^0=1$. Again $I(4,u^a,v^b)$ is the whole ring, and $\operatorname{tr}(A^0B'^a)=\operatorname{tr}(B'^a)$ belongs to it.

The cases $a=1$ and $b=1$ are covered by Lemmas~\ref{le:a1} and~\ref{le:b1}, respectively.

We now prove the induction step.
By Lemma~\ref{le:cohn_properties}, $\operatorname{tr}(A^bB'^a)$ is a homogeneous polynomial of degree $a+b$ in $u,v,w$.
From the identities
\[
A^2-(u+v+w)A+vwE=0, \qquad B'^2-(u+v+w)B'+uwE=0,
\]
we obtain two recurrences for $\operatorname{tr}(A^bB'^a)$.
\begin{equation}
\operatorname{tr}(A^b B'^a) = (u+v+w)\operatorname{tr}(A^{b-1}B'^a) - vw \operatorname{tr}(A^{b-2}B'^a),
\label{eq:rec-b}
\end{equation}
\begin{equation}
\operatorname{tr}(A^b B'^a) = (u+v+w)\operatorname{tr}(A^b B'^{a-1}) - uw \operatorname{tr}(A^b B'^{a-2}).
\label{eq:rec-a}
\end{equation}
By the induction hypothesis,
\[
\operatorname{tr}(A^{b-1}B'^a) \in I(4, u^a, v^{b-1}), \qquad
\operatorname{tr}(A^{b-2}B'^a) \in I(4, u^a, v^{b-2}).
\]

It follows from recurrence~\eqref{eq:rec-b} that
$
\operatorname{tr}(A^b B'^a) \in I(4, u^a, v^{b-1}).
$

Similarly, recurrence~\eqref{eq:rec-a} gives
$
\operatorname{tr}(A^b B'^a) \in I(4, u^{a-1}, v^b).
$

These two inclusions show that the coefficients of all monomials $u^iv^jw^k$ with $i<a$ and $j<b$ in $\operatorname{tr}(A^bB'^a)$ are divisible by $4$, with the possible exception of the coefficient of $u^{a-1}v^{b-1}w^2$.
This last coefficient is divisible by $4$ by Lemma~\ref{le:corner}.

This proves that $\operatorname{tr}(A^bB'^a)\in I(4,u^a,v^b)$.
\end{proof}

\section{Proof of the main result}

\begin{proof}[Proof of Theorem~\ref{th:main}]

\begin{Le}\label{le:nonzero_divisor}
In the quotient ring $\Z[u,v,w]/I(4,u^a,v^b)$, the polynomial $u+v+w$ is a nonzerodivisor.
\end{Le}

\begin{proof} 
Consider the ring isomorphisms
\[
\Z[u,v,w]/I(4, u^a, v^b) \cong \Z_4[u,v,w]/I(u^a, v^b) \cong \bigl(\Z_4[u,v]/I(u^a, v^b)\bigr)[w].
\]
In a polynomial ring over a commutative ring with identity, the monic polynomial $w+(u+v)$ is a nonzerodivisor.
Hence $u+v+w$ is a nonzerodivisor in the original quotient ring.
\end{proof}

Applying Theorem~\ref{th:cohn_trace}, property~$3^\circ$ of Lemma~\ref{le:cohn_properties}, and Proposition~\ref{le:main}, in that order, we obtain
\[
(u+v+w)P_{\frac{a}{b}}(u,v,w)
= \operatorname{tr} C_{\frac{a}{b}}
\underset{4}{\equiv}
\operatorname{tr}(A^bB'^a)
\in I(4,u^a,v^b).
\]
By Lemma~\ref{le:nonzero_divisor}, $u+v+w$ is a nonzerodivisor in the quotient ring, so
\[
P_{\frac{a}{b}}(u,v,w) \in I(4, u^a, v^b).
\]
Thus the coefficient of every monomial \(u^iv^jw^k\) with \(i<a\) and \(j<b\) in \(P_{\frac{a}{b}}(u,v,w)\) is divisible by \(4\).
On setting \(w=1\), the coefficient of \(u^iv^j\) in \(P_{\frac{a}{b}}(u,v,1)\) equals the coefficient of \(u^iv^jw^{a+b-1-i-j}\) in the homogeneous polynomial and is therefore also divisible by \(4\).
It follows that all coefficients of \(u^iv^j\) with \(i<a\) and \(j<b\) in \(P_{\frac{a}{b}}(u,v,1)\) are divisible by \(4\).
Consequently, every lattice point of the Newton polygon of \(P_{\frac{a}{b}}(u,v,1)\) lying strictly inside the critical triangle has weight divisible by \(4\).

\end{proof}

\section*{Acknowledgments}
The author thanks his advisor, Aleksey Ustinov, for posing the problem, for his close attention to the work at every stage, and for helpful discussions.
The author is also grateful to Andrei Khachiiants for his interest in this work and for helpful discussions.
\section*{Concluding remarks}
After completing this manuscript, the author learned of another proof of the Evans--Veselov--Winn Factor~$4$ Conjecture, obtained by Ali Romman with the aid of GPT-6.2 Astra and posted on GitHub~\cite{romman_factor_four}. The two proofs follow broadly similar lines. 

Romman's proof is shorter. A few algebraic simplifications allow him to
dispense with Cohn matrices and reduce the argument to the direct
verification of several nontrivial identities.

Our proof makes essential use of Cohn matrices. We hope that pen-and-paper mathematicians will find our proof easier to follow.

\end{document}